\documentclass[11pt,reqno]{amsart}

\usepackage{amssymb}

\newtheorem{theorem}{Theorem}
\newtheorem{lemma}{Lemma}

\newtheorem{definition}{Definition}
\newtheorem{conjecture}{Conjecture}
\newtheorem{remark}{Remark}

\title{Persistence and shadowing for linear operators}

\author{C.A. Morales}
\address{Hangzhou International Innovation Institute of Beihang University,  
Hangzhou 311115, China.}
\email{tchivatze@gmail.com}

\author{H. Villavicencio}
\address{Instituto de Matem\'atica y Ciencias Afines\\ Universidad Nacional de Ingenier\'ia, Lima, Peru.}
\email{hvillavicencio@imca.edu.pe}

\begin{document}

\begin{abstract}
We prove that an expansive linear operator on an infinite-dimensional
Banach space is not persistent in the sense of Lewowicz \cite{l}. The same
holds for an equicontinuous linear operator on any Banach
space. We show that shadowing and $L$-shadowing are equivalent for
linear operators and that strong persistence implies both properties.
No normal operator on an infinite-dimensional Hilbert space is
strongly persistent. We also compare persistence with topological
stability and shadowing on closed smooth manifolds and Banach spaces.
\end{abstract}


\maketitle

\section{Introduction}

\noindent
Throughout, $X$ is a complex Banach space, and a linear operator
$T\colon X\to X$ is assumed to be bounded and invertible.
The operator $T$ is \emph{hyperbolic} if its spectrum is disjoint
from the unit circle.

For maps $f,g$ of a metric space $(X,d)$ into itself, set
\[
d_\infty(f,g)=\sup_{z\in X}d(f(z),g(z)).
\]

\begin{definition}
A homeomorphism $f\colon X\to X$ is \emph{persistent} if for each
$\varepsilon>0$ there is a $\delta>0$ such that, for every
homeomorphism $g$ with $d_\infty(f,g)<\delta$ and every $x\in X$,
there is a $y\in X$ with
\[
d\bigl(f^n(x),g^n(y)\bigr)\le\varepsilon
\qquad(n\in\mathbb Z).
\]
\end{definition}

This is the orbit-tracking condition in Lewowicz's definition of
persistence~\cite{l}. Choi and Lee~\cite{c} call the corresponding
property $\mathcal T_h$-inverse shadowing, using the distance
$\max\{d_\infty(f,g),d_\infty(f^{-1},g^{-1})\}$ on homeomorphisms.
The two distances give the same neighborhoods at a linear operator
$T$, since
\[
d_\infty(g^{-1},T^{-1})
\le \|T^{-1}\|\,d_\infty(g,T).
\]
Choi and Lee prove that a linear operator on a finite-dimensional
complex Banach space is persistent if and only if it is hyperbolic.

A sequence $(x_n)_{n\in\mathbb Z}$ is a \emph{$\delta$-pseudo-orbit}
of $f$ if $d(f(x_n),x_{n+1})\le\delta$ for all $n\in\mathbb Z$.
Write $X_\delta^{\mathbb Z}(f)$ for the space of such sequences
with the topology inherited from the product space $X^{\mathbb Z}$.
For $\varphi\colon X\to X_\delta^{\mathbb Z}(f)$, let
$\varphi^n(y)$ denote the $n$th coordinate of $\varphi(y)$.

\begin{definition}
A homeomorphism $f\colon X\to X$ is \emph{strongly persistent}
if for each $\varepsilon>0$ there is a $\delta>0$ such that,
for every $x\in X$ and every continuous map
$\varphi\colon X\to X_\delta^{\mathbb Z}(f)$ with
$\varphi^0=\mathrm{id}_X$, there is a $y\in X$ with
\[
d\bigl(f^n(x),\varphi^n(y)\bigr)\le\varepsilon
\qquad(n\in\mathbb Z).
\]
\end{definition}

Strong persistence is $\mathcal T_c$-inverse shadowing in the
terminology of Choi and Lee~\cite{c}. It implies persistence,
since a sufficiently close homeomorphism $g$ defines a continuous
method by $\varphi^n(y)=g^n(y)$.

A homeomorphism $f$ is \emph{expansive} if there is a $c>0$ such
that for every $x\ne y$ there is an $n\in\mathbb Z$ with
$d(f^n(x),f^n(y))>c$. For a linear operator, expansiveness is
equivalent to every nonzero vector having an unbounded two-sided
orbit~\cite{bcdmp}. We call $f$ \emph{equicontinuous} if the
family $(f^n)_{n\in\mathbb Z}$ is equicontinuous.

\begin{theorem}\label{thm:main}
Let $T$ be a linear operator on a nonzero Banach space $X$.
\begin{enumerate}
\item If $T$ is expansive and $X$ is infinite-dimensional, or if
      $T$ is equicontinuous, then $T$ is not persistent.
\item If $T$ is persistent, then $I-T$ is surjective.
\item If $X$ is an infinite-dimensional Hilbert space and $T$ is
      normal, then $T$ is neither persistent nor strong persistent.
\end{enumerate}
\end{theorem}

A homeomorphism $f$ has \emph{shadowing} if for each
$\varepsilon>0$ there is a $\delta>0$ such that every
$\delta$-pseudo-orbit $(x_n)$ admits a point $y$ with
$\sup_{n\in\mathbb Z}d(x_n,f^n(y))\le\varepsilon$.
It has \emph{$L$-shadowing} if for each $\varepsilon>0$ there is
a $\delta>0$ such that every $\delta$-pseudo-orbit $(x_n)$ whose
one-step errors tend to zero as $|n|\to\infty$ admits a point
$y$ satisfying
\[
\sup_{n\in\mathbb Z}d(x_n,f^n(y))\le\varepsilon,
\qquad
d(x_n,f^n(y))\to0\quad\text{as }|n|\to\infty.
\]

Persistence does not imply shadowing for general homeomorphisms.
A pseudo-Anosov homeomorphism of a closed orientable surface of genus
at least two is persistent but fails
the shadowing property. The following result
establishes the implication for linear operators on Banach spaces.

\begin{theorem}\label{thm:persistence-shadowing}
Every persistent linear operator on a Banach space has shadowing
and $L$-shadowing.
\end{theorem}

The converse fails on every infinite-dimensional Banach space.
The next theorem shows that even an operator with both shadowing
properties and topological stability can fail persistence.

A homeomorphism $f\colon X\to X$ is \emph{topologically stable}
if for each $\varepsilon>0$ there is a $\delta>0$ such that,
whenever $g$ is a homeomorphism with $d_\infty(f,g)<\delta$,
there is a continuous map $h\colon X\to X$ satisfying
\[
h\circ g=f\circ h,
\qquad
d_\infty(h,\mathrm{id}_X)\le\varepsilon.
\]

\begin{theorem}\label{thm:stability-persistence}
On every infinite-dimensional Banach space, there is a linear
operator that is topologically stable and has both shadowing and
$L$-shadowing, yet fails persistence and hence strong persistence.
\end{theorem}

\section{Preliminaries}

\begin{lemma}\label{lem:deletion}
Let $X$ be an infinite-dimensional Banach space and let $r>0$.
There is a homeomorphism $h\colon X\to X\setminus\{0\}$ that fixes
every $x$ with $\|x\|\ge r$ and satisfies
\[
\sup_{x\in X}\|h(x)-x\|\le 2r,\qquad
\sup_{z\in X\setminus\{0\}}\|h^{-1}(z)-z\|\le 2r.
\]
\end{lemma}

\begin{proof}
Klee's theorem~\cite{k} gives a homeomorphism
$h_1\colon X\to X\setminus\{0\}$ supported on the unit ball.
It fixes the unit sphere by continuity. The map
$h(x)=r h_1(x/r)$ therefore fixes every $x$ with $\|x\|\ge r$.
By bijectivity, it maps $B(0,r)$ onto $B(0,r)\setminus\{0\}$.
Both $h$ and $h^{-1}$ fix points outside $B(0,r)$ in their
respective domains. Inside the ball, each moves points by at most
its diameter $2r$.
\end{proof}

\begin{lemma}\label{lem:expansive-perturbation}
Let $T$ be an expansive linear operator on an infinite-dimensional
Banach space $X$. For every $\eta>0$ there is a homeomorphism
$g\colon X\to X$ with $d_\infty(T,g)<\eta$ whose two-sided orbits
are all unbounded. In particular, $T$ fails persistence.
\end{lemma}

\begin{proof}
Choose $r>0$ with $2r(1+\|T\|)<\eta$ and take $h$ from
Lemma~\ref{lem:deletion}. Since $T$ restricts to a homeomorphism
of $X\setminus\{0\}$, the map $g=h^{-1}\circ T\circ h$ is a
homeomorphism of $X$. For every $y\in X$,
\begin{align*}
\|g(y)-T(y)\|
&\le \|h^{-1}(T(h(y)))-T(h(y))\|
     +\|T(h(y))-T(y)\|\\
&\le 2r(1+\|T\|).
\end{align*}
Thus $d_\infty(T,g)<\eta$. If the two-sided $g$-orbit of $y$ were
bounded, then $T^nh(y)=h(g^n(y))$ would also be bounded because
$h$ has bounded displacement. Expansiveness would give $h(y)=0$,
which is impossible. Hence no $g$-orbit tracks the fixed orbit
of $0$ within any finite tolerance.
\end{proof}

The lemma below prove some part of Theorem \ref{thm:persistence-shadowing}.

\begin{lemma}\label{lem:persistent-shadowing}
Every persistent linear operator on a Banach space has shadowing.
\end{lemma}

\begin{proof}
The assertion is immediate on the zero space. Suppose $X\ne\{0\}$.
We first show that a persistent $T$ has infinite order. If
$T^m=I$ for some $m\ge1$, the equivalent norm
\[
\|x\|_*=\max_{0\le j<m}\|T^jx\|
\]
makes $T$ an isometry. Persistence is invariant under equivalent
norms. For $a>0$, the map
\[
g_a(x)=\left(1+\frac{a}{1+\|x\|_*}\right)Tx
\]
is a homeomorphism, since its radial part sends $r$ to
$r+ar/(1+r)$, a strictly increasing homeomorphism of
$[0,\infty)$ onto itself. Its uniform distance from $T$ in the
equivalent norm is at most $a$. Every nonzero forward $g_a$-orbit
has radii tending to infinity, since the radial map strictly
increases positive radii and has no positive fixed point.
The fixed orbit at $0$ and the escaping orbits both fail to
track a $T$-orbit on the unit sphere within $1/2$.
Thus $T$ would fail persistence.

Now fix $\varepsilon>0$ and take $\delta>0$ from persistence,
shrinking it so that $2\delta\|T^{-1}\|<\varepsilon$.
Let $x_0,\ldots,x_N$ be a finite $\delta/2$-pseudo-orbit with
$N\ge1$, and put $e_j=x_{j+1}-Tx_j$ for $0\le j<N$.
Since $T$ has infinite order, the spaces $\ker(T^k-I)$,
$1\le k\le N$, are proper. Choose $v$ outside their union
and scale it so that $v,Tv,\ldots,T^Nv$ are pairwise more
than $4\varepsilon$ apart.

For $0\le j<N$, set
\[
\chi_j(y)=\max\!\left\{0,\min\!\left\{1,
2-\frac{\|y-T^jv\|}{\varepsilon}\right\}\right\},
\qquad
u(y)=\sum_{j=0}^{N-1}\chi_j(y)e_j.
\]
The supports of the $\chi_j$ are disjoint. Therefore
$\|u\|_\infty\le\delta/2$. Each cutoff is
$1/\varepsilon$-Lipschitz, and at most two summands can contribute
to $u(y)-u(z)$, so $\operatorname{Lip}(u)\le\delta/\varepsilon$.
In particular, $\operatorname{Lip}(T^{-1}u)<1$.
The map $g=T+u$ is a homeomorphism: solving $g(y)=z$ amounts to
finding the fixed point of the contraction
$y\mapsto T^{-1}z-T^{-1}u(y)$, and the same Lipschitz bound gives
continuity of the inverse. Also $d_\infty(T,g)<\delta$.

By persistence there is a $g$-orbit $(y_j)$ with
$\|y_j-T^jv\|\le\varepsilon$ for all $j\in\mathbb Z$.
Set $w_j=y_j-T^jv$. For $0\le j<N$, the cutoff at $T^jv$
gives $u(y_j)=e_j$, so
\[
w_{j+1}=Tw_j+e_j,\qquad
x_{j+1}-w_{j+1}=T(x_j-w_j).
\]
Hence the exact orbit through $x_0-w_0$ tracks the original
finite segment within $\varepsilon$. This proves finite
shadowing, which is equivalent to shadowing for invertible
Banach-space operators~\cite[Theorem~1]{bp}.
\end{proof}

In \cite[Question~11]{l2} the authors asked whether
surjectivity of the difference operator on bounded sequences
implies surjectivity on sequences vanishing at both ends.

\begin{lemma}\label{lem:c0-surjectivity}
Let $T$ be a bounded linear operator on a Banach space $X$ and define
\[
T_\infty\colon\ell^\infty(\mathbb Z,X)\to\ell^\infty(\mathbb Z,X),
\qquad (T_\infty y)_n=y_{n+1}-Ty_n.
\]
If $T_\infty$ is surjective, then
\[
T_\infty\bigl(c_0(\mathbb Z,X)\bigr)=c_0(\mathbb Z,X),
\]
where $c_0(\mathbb Z,X)$ consists of sequences $(y_n)$ with
$\|y_n\|\to0$ as $|n|\to\infty$.
\end{lemma}

\begin{proof}
Write $T_0$ for the restriction of $T_\infty$ to
$c_0(\mathbb Z,X)$, with codomain $c_0(\mathbb Z,X)$.
By the open mapping theorem, there is $K>0$ such that each
$z\in\ell^\infty(\mathbb Z,X)$ has a preimage $y$ with
$\|y\|_\infty\le K\|z\|_\infty$.

Identify $c_0(\mathbb Z,X)^*$ with $\ell^1(\mathbb Z,X^*)$.
For $a$ in this dual, $(T_0^*a)_n=a_{n-1}-T^*a_n$.
Absolute convergence and a change of index give
\[
\langle a,T_\infty y\rangle=\langle T_0^*a,y\rangle
\qquad(y\in\ell^\infty(\mathbb Z,X)).
\]
Using a bounded preimage of each $z$ gives
\[
|\langle a,z\rangle|\le K\|T_0^*a\|_1\|z\|_\infty.
\]
Taking the supremum over $\|z\|_\infty\le1$ yields
$\|a\|_1\le K\|T_0^*a\|_1$. Thus $T_0^*$ is injective and
has closed range. The closed range theorem gives that $T_0$
has closed range, and injectivity of $T_0^*$ gives density
of that range. Therefore $T_0$ is surjective.
\end{proof}

\begin{lemma}\label{lem:l-shadowing}
A linear operator on a Banach space has shadowing if and only if
it has $L$-shadowing.
\end{lemma}

\begin{proof}
Suppose $T$ has shadowing. Given $z\in\ell^\infty(\mathbb Z,X)$,
solve $x_{n+1}-Tx_n=z_n$ in both directions from $x_0=0$.
Choose $s>0$ small enough that $(sx_n)$ has one-step errors
within the shadowing tolerance for accuracy $1$. There is
$p\in X$ with $\sup_n\|sx_n-T^np\|\le1$. Hence
$y_n=x_n-s^{-1}T^np$ defines a bounded solution of
$T_\infty y=z$.

By Lemma~\ref{lem:c0-surjectivity}, $T_0$ is surjective.
The open mapping theorem gives $K_0>0$ such that every
$z\in c_0(\mathbb Z,X)$ has a solution $y\in c_0(\mathbb Z,X)$
with
\[
y_{n+1}-Ty_n=z_n\quad(n\in\mathbb Z),
\qquad
\|y\|_\infty\le K_0\|z\|_\infty.
\]
This gives $L$-shadowing by the characterization of in \cite[Lemma~10]{l2}.

Conversely, extend a finite pseudo-orbit by exact orbits at both
ends, using $T^{-1}$ at the backward end. Its errors vanish
outside a finite interval. Applying $L$-shadowing and restricting
to the original segment gives finite shadowing, which is
equivalent to shadowing~\cite[Theorem~1]{bp}.
\end{proof}

The following alternative proof of Lemma \ref{lem:l-shadowing} was provided to us by Professor Pituk:

\begin{proof}[Alternative proof of Lemma~\ref{lem:l-shadowing}]
By Dragi\v{c}evi\'c and Pituk~\cite[Proposition~3.2]{dp2},
the two-sided limit shadowing property is equivalent to the
surjectivity of the difference operator $C_0$ on
$c_0(\mathbb Z,X)$. By the observation following Lemma~10 on
p.~558 \cite{l2}, the $L$-shadowing
property is also equivalent to the surjectivity of $C_0$, which
is denoted there by the restriction of $T_\infty$ to $c_0(X)$.
Consequently, two-sided limit shadowing and $L$-shadowing are
equivalent. Since Dragi\v{c}evi\'c and
Pituk~\cite[Theorem~2.1]{dp2} establish the equivalence
between shadowing and two-sided limit shadowing, it follows that
shadowing and $L$-shadowing are equivalent for linear operators
on Banach spaces.
\end{proof}

This argument also gives an
affirmative answer to Question~11 in \cite{l2} and extends Corollary~2 in this last reference to arbitrary Banach spaces.

\section{Proof of the theorems}

\begin{proof}[Proof of Theorem~\ref{thm:main}]
\emph{Item (1).}
The expansive case follows from
Lemma~\ref{lem:expansive-perturbation}.
If $T$ is equicontinuous, then it fails shadowing by
\cite[Theorem~2]{lm-equicontinuity}.
Since persistence implies shadowing by
Lemma~\ref{lem:persistent-shadowing}, $T$ fails persistence.

\emph{Item (2).}
Suppose $T$ is persistent. Take $\delta>0$ for tracking
accuracy $1$. For any $b\in X$ with $\|b\|<\delta$, the affine
homeomorphism $g(y)=Ty+b$ satisfies $d_\infty(T,g)=\|b\|$.
Persistence at the orbit of $0$ gives a forward $g$-orbit
$(y_k)_{k\ge0}$ with $\|y_k\|\le1$. Its Ces\`aro averages
$a_N=N^{-1}\sum_{k=0}^{N-1}y_k$ satisfy
\[
\|a_N\|\le1,\qquad
(I-T)a_N=b+\frac{y_0-y_N}{N}.
\]
Thus every $b$ in the open ball of radius $\delta$ can be
approximated arbitrarily well by images under $I-T$ of vectors
of norm at most one.

Applying this to $\delta u/(2\|u\|)$ and rescaling, for every
$u\ne0$ we obtain a $v$ with
\[
\|v\|\le(2/\delta)\|u\|,
\qquad
\|u-(I-T)v\|\le\tfrac12\|u\|.
\]
These bounds also hold for $u=0$ with $v=0$. Starting from
$u_0=u$, choose $v_j$ by these bounds and let
$u_{j+1}=u_j-(I-T)v_j$. Then $\|u_j\|\le2^{-j}\|u\|$ and
$\sum_{j\ge0}\|v_j\|<\infty$. By completeness,
$v=\sum_{j\ge0}v_j$ exists. The residual identities and
continuity give $(I-T)v=u$.

\emph{Item (3).}
Suppose $T$ is normal on an infinite-dimensional Hilbert space
and is persistent. By Lemma~\ref{lem:persistent-shadowing},
$T$ has shadowing. For an invertible normal operator, shadowing
implies hyperbolicity~\cite[Corollary~42]{bcdmp}. Every hyperbolic
linear operator is expansive, so
Lemma~\ref{lem:expansive-perturbation} rules out persistence.
This contradiction proves that $T$ fails persistence and hence
strong persistence.
\end{proof}

In particular, every surjective linear isometry of a nonzero
Banach space fails persistence. Surjectivity of $I-T$ implies
that $T^*$ has no nonzero fixed functional, since such a
functional vanishes on the range of $I-T$. This condition rules
out the identity on a nonzero space and the unweighted bilateral
shift $S$ on $\ell^2(\mathbb Z)$. Indeed, for $(Sx)_j=x_{j-1}$,
a solution of $(I-S)x=e_0$ would be constant on each tail.
Square summability forces both constants to vanish, contrary
to $x_0-x_{-1}=1$.

\begin{proof}[Proof of Theorem~\ref{thm:persistence-shadowing}]
Let $T$ be persistent. Lemma~\ref{lem:persistent-shadowing}
gives shadowing, and Lemma~\ref{lem:l-shadowing} gives
$L$-shadowing.
\end{proof}

\begin{remark}
Since strong persistence implies persistence, every strongly
persistent linear operator has shadowing and $L$-shadowing.
\end{remark}

\begin{proof}[Proof of Theorem~\ref{thm:stability-persistence}]
Take $T=2I$ on an infinite-dimensional Banach space $X$.
Given a homeomorphism $g$ with $a=d_\infty(T,g)<\infty$, define
\[
p(y)=\lim_{n\to\infty}2^{-n}g^n(y).
\]
The limit exists because successive terms differ in norm by
at most $2^{-n-1}a$, uniformly in $y$. Thus $p$ is continuous,
$p\circ g=T\circ p$, and $d_\infty(p,\mathrm{id}_X)\le a$.
This proves topological stability.

For a pseudo-orbit $(x_n)$ of $T$, set $e_n=x_{n+1}-2x_n$ and
\[
u_n=-\sum_{j=0}^\infty 2^{-j-1}e_{n+j}.
\]
Then $u_{n+1}-2u_n=e_n$, so $(x_n-u_n)$ is an exact orbit.
Moreover, $\sup_n\|u_n\|\le\sup_n\|e_n\|$. If
$\|e_n\|\to0$ as $|n|\to\infty$, the summability of the geometric
weights gives $\|u_n\|\to0$ as $|n|\to\infty$. Thus $T$ has
shadowing and $L$-shadowing. Finally, $T$ is expansive, so
Lemma~\ref{lem:expansive-perturbation} rules out persistence
and consequently strong persistence.
\end{proof}

For the perturbation $g=h^{-1}\circ T\circ h$ of $T=2I$ in
Lemma~\ref{lem:expansive-perturbation}, the preceding limit
gives $p=h$, whose image omits $0$. In fact, any $q$ with
$q\circ g=T\circ q$ and $d_\infty(q,\mathrm{id}_X)<\infty$
must equal $p$. Indeed, $q(y)=2^{-n}q(g^n(y))$, so
\[
\|q(y)-2^{-n}g^n(y)\|
\le 2^{-n}d_\infty(q,\mathrm{id}_X)\longrightarrow0.
\]

On a closed smooth manifold, a continuous map sufficiently close
to the identity is homotopic to the identity by short geodesics
for a fixed Riemannian metric. On each component it has mod-$2$
degree one, so it is surjective. Thus the near-identity map $p$
provided by topological stability is onto for sufficiently
small tracking accuracy. Given $x$, choose $y$ with $p(y)=x$.
Then $p(g^n(y))=f^n(x)$ for all $n\in\mathbb Z$, so the
$g$-orbit of $y$ tracks the $f$-orbit of $x$ within
$d_\infty(p,\mathrm{id}_X)$. This gives persistence on closed
smooth manifolds. Ombach~\cite[p.~312]{o} notes the surjectivity
of the near-identity map in the manifold case of Walters'
stability theorem~\cite{w}. The same orbit argument applies on
any metric space when topological stability requires $p$ to be
surjective.

For linear operators on Banach spaces, \cite[Lemma~15]{l2} proved that topological stability
implies shadowing. The converse for invertible operators on
complex Banach spaces is given by Dragi\v{c}evi\'c and
Pituk~\cite[Theorem~3.2]{dp}.

The counterexample also has a nonexpansive variant. Take a
nonhyperbolic bilateral weighted shift $S$ with shadowing on
$H=\ell^2(\mathbb Z)$, as in Bernardes et al.~\cite{bcdmp}.
The shift is nonexpansive because expansiveness and shadowing
together imply hyperbolicity~\cite{b2}. Then $S\oplus 2I$ on
$H\oplus H$ is nonexpansive and has shadowing by tracking the
two coordinates separately. It therefore has $L$-shadowing
and is topologically stable. If $g$ is a perturbation of $2I$
from Lemma~\ref{lem:expansive-perturbation}, then $S\oplus g$
is uniformly close to $S\oplus 2I$ in the maximum norm. No
orbit of $S\oplus g$ can track the zero orbit because its
second coordinate has an unbounded two-sided orbit. Thus
$S\oplus 2I$ fails persistence and strong persistence.

Nonhyperbolic generalized hyperbolic bilateral weighted shifts
are natural candidates for persistence. The structural stability
result of Bernardes and Messaoudi~\cite{b2} gives near-identity
conjugacies for perturbations $g=T+u$ when both
$\|u\|_\infty$ and the Lipschitz constant of $u$ are small.
Persistence requires tracking for arbitrary homeomorphisms
uniformly close to $T$. By Theorem~\ref{thm:persistence-shadowing},
any persistent linear operator on an infinite-dimensional Banach
space must have shadowing and $L$-shadowing. Theorem~\ref{thm:main}
also forces it to be nonexpansive.

The finite-dimensional case is settled by Choi and Lee~\cite{c}
for persistence. The infinite-dimensional existence problem leads
to the following conjecture.

\begin{conjecture}\label{conj:persistence}
For a complex Banach space $X$, the following are equivalent.
\begin{enumerate}
\item $X$ is finite-dimensional.
\item $X$ admits a persistent linear operator.
\item $X$ admits a strongly persistent linear operator.
\end{enumerate}
\end{conjecture}

The unresolved implication is that the existence of a persistent
linear operator forces $X$ to be finite-dimensional.
If true this conjecture would imply the equivalence between persistent and strongly persistent for linear operators on Banach spaces.

\section*{Acknowledgements}

\noindent
The first author thanks the Institute for Mathematics and Affine Sciences (IMCA) in Lima-Peru, for its warm hospitality during the preparation of this work.
This work was partially supported by the program MathAmSud N° PE501092626-2024.

\section*{Declaration of competing interest}

\noindent
There is no competing interest.

\section*{Data availability}

\noindent
No data was used for the research described in the article.

\end{document}